\documentclass[12pt,a4paper,reqno]{amsart}
\usepackage{amssymb,amsfonts,mathrsfs}
\usepackage[T1]{fontenc}
\usepackage[utf8]{inputenc}
\usepackage[english]{babel}
\usepackage{enumerate}
\usepackage{color}
\usepackage{lmodern}
\usepackage{graphicx}
\usepackage[hidelinks,bookmarks=false]{hyperref}

\advance\textwidth30mm \advance\hoffset-14mm
\advance\textheight30mm \advance\voffset-18mm
\newtheorem{thm}{Theorem}
\newtheorem{lem}{Lemma}
\newtheorem{cor}{Corollary}
\newtheorem{prop}{Proposition}
\theoremstyle{remark}
\newtheorem{rem}{Remark}
\theoremstyle{definition}
\newtheorem{defn}{Definition}

\renewcommand\Im{\operatorname{Im}}
\newcommand\supp{\operatorname{supp}}
\newcommand\dist{\operatorname{dist}}
\newcommand\diam{\operatorname{diam}}
\newcommand\Cdot{{\mskip2mu\cdot\mskip2mu}}
\renewcommand\sinh{\operatorname{sh}}
\renewcommand\cosh{\operatorname{ch}}
\newcommand\arsinh{\operatorname{arsh}}

\newcommand\proj{\operatorname{proj}}
\newcommand\pr{\operatorname{pr}}
\newcommand\clip{\operatorname{clip}}
\newcommand\osc{\operatorname{osc}}

\begin{document}

\title[Uniform approximation and widths on the sphere]{Uniform approximation
and widths of the classes $H^\omega$ on the sphere}

\author{D.\,V.~Gorbachev}
%\address{Saint Petersburg State University}
\email{dvgmail@mail.ru}
%\thanks{This research was supported by the Ministry of Science and Higher
%Education of the Russian Federation under Agreement No.~075-15-2025-013.}
\date{}



\begin{abstract}
We study best uniform approximation by spherical polynomials and Kolmogorov
widths for the H\"older classes $H^\omega$, including the Lipschitz classes
$H^\alpha$, $0<\alpha\le 1$, on the sphere~$\mathbb S^m$. We establish the
Bernstein-type limit relation
$n^\alpha
E_n(H^\alpha)\to\mathcal A_{\alpha,m}$, where
$\mathcal A_{\alpha,m}$ is the error of best approximation of the class
$H^\alpha(\mathbb R^m)$ by entire functions of spherical exponential type at
most $1$. For concave regularly varying moduli of continuity of index
$0\le\alpha\le1$, we obtain the exact asymptotics of the best approximation
error. For $0\le\alpha<1$, we prove a comparison theorem that isolates the
slowly varying factor. For Kolmogorov widths, we prove an analogous
comparison theorem for $0\le\alpha<1$ and obtain the corresponding upper
bound at the endpoint $\alpha=1$. We determine the optimal argument in
Jackson's inequality with the least concave majorant of the modulus of
continuity. We also obtain bounds for the constant $\mathcal A_{1,m}$.
\end{abstract}

\maketitle

%\tableofcontents

\section{Introduction}

\subsection{Aim of the paper}
Let $m\in\mathbb N$ and let $\mathbb S^m=\{x\in\mathbb R^{m+1}\colon |x|=1\}$
be the unit Euclidean sphere with the geodesic metric
$\rho(x,y)=\arccos\langle
x,y\rangle$, so that $\diam \mathbb S^m=\pi$. We
write $\sigma_{m}$ for the normalized surface measure on $\mathbb S^{m}$ and
$C(\mathbb S^m)$ for the space of continuous real-valued functions on
$\mathbb S^m$ with the uniform norm $\|\Cdot\|_\infty$. Let $\mathcal H_k$ be
the space of spherical harmonics of degree~$k$ and let $\proj_k$ be the
orthogonal projection onto this space. Then
$\Pi_n=\bigoplus_{k=0}^n\mathcal H_k$ is the space of spherical polynomials
of degree at most $n$. We write $B_r^m=\{x\in\mathbb R^m\colon |x|<r\}$,
$r>0$. For positive quantities $A$ and $B$, we write $A\lesssim B$ if
$A\le CB$ for some constant $C>0$, $A\asymp B$ if both $A\lesssim B$ and
$B\lesssim A$ hold, and $A\sim B$ if $A/B\to1$. When necessary, we indicate
the domain of the functions, as in $\Pi_n(\mathbb S^m)$.

A modulus of continuity $\omega$ is a continuous nondecreasing subadditive
function on $[0,\infty)$ such that $\omega(0)=0$ and $\omega(t)>0$ for $t>0$.
For $f\in C(\mathbb S^m)$, set
\[
\omega_f(t)=\sup_{\rho(x,y)\le t}|f(x)-f(y)|.
\]
For $\lambda\ge0$, define the H\"older class
\[
\lambda H^\omega=
\bigl\{f\in C(\mathbb S^m)\colon
\omega_f(t)\le\lambda\omega(t),\ t\ge0\bigr\}.
\]
For $\lambda=1$ we simply write $H^\omega$, and for $\lambda=0$ the class
$0H^\omega$ consists of the constant functions. For $0<\alpha\le1$, set
$H^\alpha=H^{t^\alpha}$.

For $f\in C(\mathbb S^m)$ and $A,F\subset C(\mathbb S^m)$, set
\[
\dist(f,F)=\inf_{g\in F}\|f-g\|_\infty,\quad
\dist(A,F)=\sup_{f\in A}\,\dist(f,F).
\]
We consider the following classical quantities from approximation theory. For
a function $f$ and for the class $H^\omega$, the errors of best approximation
by spherical polynomials are
\[
E_n(f)=\dist(f,\Pi_n),\quad
E_n(H^\omega)=\dist(H^\omega,\Pi_n),
\]
respectively. The Kolmogorov width of $H^\omega$ is
\[
d_N(H^\omega)
=\inf_{\substack{F\subset C(\mathbb S^m)\\ \dim F\le N}}
\dist(H^\omega,F).
\]

Our main aim is to obtain sharp results on the approximation of the classes
$H^\omega$ on the sphere. We study the asymptotics of best uniform
approximation and of Kolmogorov widths, prove comparison theorems for
regularly varying moduli, and investigate sharp Jackson inequalities and the
corresponding limiting constants.

\subsection{Brief historical overview}
We build on classical sharp results for the circle $\mathbb S^1$, where
$\Pi_n$ is the space of trigonometric polynomials of degree at most $n$.

\subsubsection*{Best approximation on the circle}
N.\,P.~Korneichuk~\cite{Ko61} proved that for every concave modulus of
continuity
\begin{equation}\label{eq:Korneichuk}
E_{n-1}(H^\omega) =\frac{1}{2}\,\omega\Bigl(\frac{\pi}{n}\Bigr),\quad n\ge1.
\end{equation}
The key step in the proof of the upper bound is an intermediate approximation
by functions in the Lipschitz class $\lambda H^1$ with constant
$\lambda\ge 0$. Indeed,
\[
E_{n-1}(H^\omega) \le \dist(H^\omega,\lambda H^1)+E_{n-1}(\lambda H^1),
\]
where
\[
\dist(H^\omega,\lambda H^1) =\frac{1}{2}\,\max_{0\le t\le
\pi}\bigl\{\omega(t)-\lambda t\bigr\},
\]
and, by Favard's theorem,
\[
E_{n-1}(\lambda H^1)=\frac{\lambda \pi}{2n}.
\]
Taking $\lambda$ to be the slope of a supporting line to the graph of
$\omega$ at $\pi/n$, we obtain the required upper bound
in~\eqref{eq:Korneichuk}. A suitable function in $H^\omega$ gives the
matching lower bound.

Using~\eqref{eq:Korneichuk} and the fact that the least concave majorant
$\widetilde\omega_f$ exists and satisfies
\begin{equation}\label{omega-omega-tilde}
\omega_f(t)\le \widetilde\omega_f(t)\le 2\omega_f(t),
\end{equation}
N.\,P.~Korneichuk~\cite{Ko62} also derived the sharp Jackson inequality
\[
E_{n-1}(f)\le \omega_f\Bigl(\frac{\pi}{n}\Bigr), \quad f\in C(\mathbb S^1).
\]
The best constant independent of $n$ is $1$. For fixed $n$,
Korneichuk~\cite{Ko82} showed that the best constant is at least $1-1/(2n)$
and conjectured that this bound is sharp. His conjecture appears to remain
open.

\subsubsection*{A metric formulation}
Let $(M,\rho)$ be a compact metric space. The method of intermediate
approximation has a natural metric formulation in terms of the $K$-functional
\[
K(t,f)= \inf_{\lambda\ge0}\,\bigl\{\dist(f,\lambda H^1)+\lambda t\bigr\}, \quad
t\ge0.
\]
Brudnyi's formula, published in~\cite{MS77} and later used in~\cite{Go83},
reads
\[
K(t,f)=\frac12\,\widetilde\omega_f(2t),\quad 0\le2t\le\diam M.
\]

Let $F\subset C(M)$ be a linear subspace and suppose that
$e=\dist(H^1,F)<\infty$. Then
\[
\dist(f,F)\le \inf_{\lambda\ge0}\,
\bigl\{\dist(f,\lambda H^{1})+
\lambda\dist(H^{1},F)\bigr\}=K(e,f).
\]
By Lemma~\ref{lem:constants-F}, we have $2e\le\diam M$. If $f\in H^\omega$
and the modulus $\omega$ is concave, then
$\widetilde\omega_f(t)\le\omega(t)$, and Brudnyi's formula gives
$\dist(f,F)\le (1/2)\omega(2e)$. Thus
\[
\dist(H^\omega,F)\le\frac12\,\omega(2e).
\]

For example, when $M=\mathbb S^1$, Favard's theorem gives
\[
\dist(H^1,\Pi_{n-1})=\frac{\pi}{2n},
\]
which yields the upper bound in~\eqref{eq:Korneichuk}.

\subsubsection*{Kolmogorov widths on the circle}
In one dimension, V.\,M.~Tikhomirov~\cite{Ti60} proved the classical identity
\[
d_{2n-1}(H^1) =\frac{\pi}{2n}, \quad n\ge1.
\]
For an arbitrary concave modulus of continuity $\omega$,
N.\,P.~Korneichuk~\cite{Ko63} proved that
\[
d_{2n-1}(H^\omega) =\frac{1}{2}\,\omega\Bigl(\frac{\pi}{n}\Bigr),
\]
and V.\,I.~Ruban~\cite{Ru74} proved the same formula for $d_{2n}(H^\omega)$.

Since $\dim\Pi_{n-1}=2n-1$, it follows from~\eqref{eq:Korneichuk} that
\[
d_{2n-1}(H^\omega)
\le E_{n-1}(H^\omega)
=\frac{1}{2}\,\omega\Bigl(\frac{\pi}{n}\Bigr).
\]
Thus the space $\Pi_{n-1}$ of trigonometric polynomials is extremal. The
lower bound goes back to Tikhomirov's theorem~\cite{Ti60} and relies on the
fact that the signs of a function can be prescribed independently at $2n$
equally spaced points on the circle.

\subsubsection*{Metric bounds}
V.\,F.~Babenko and S.\,A.~Pichugov~\cite{BP94} further developed the
geometric idea behind the lower bound. For an arbitrary modulus of continuity
$\omega$ and a compact metric space $(M,\rho)$, they obtained the two-sided
estimate
\begin{equation}\label{BP-estim}
\frac{1}{2}\,\omega(\delta_{N+1}) \le d_N(H^\omega) \le
\frac{1}{2}\,\omega(2r_N).
\end{equation}
Here $\delta_{N+1}$ is the largest possible minimum pairwise distance among
$N+1$ points of $M$, and $r_N$ is the smallest radius for which $M$ can be
covered by $N$ balls of that radius. We have $r_N\le\delta_{N+1}\le2r_N$. In
a geodesic metric space, $\delta_{N+1}/2$ is the optimal packing radius for
$N+1$ balls with disjoint interiors. An earlier lower bound of the
form~\eqref{BP-estim}, due to G.\,G.~Lorentz~\cite{Lo60}, has
$\delta_{N+1}(M)/2$ as the argument of the modulus.

The equality $\delta_{N+1}=2r_N$ holds in some metric spaces. For example,
for the cube
\[
M=[0,1]^m,\quad \rho(x,y)=\|x-y\|_\infty,
\]
taking $N=k^m$ gives $\delta_{N+1}=1/k=2r_N$. Such configurations are related
to the notion of a \emph{cubed space} introduced by
V.\,M.~Tikhomirov~\cite{Ti60}. In particular, for $m=1$ we recover the exact
formula of Yu.\,I.~Grigoryan~\cite{Gr73}
\[
d_N(H^\omega([0,1]))=\frac{1}{2}\,\omega\Bigl(\frac{1}{N}\Bigr).
\]

On the sphere with its standard geodesic metric, optimal packings and
coverings generally differ. Even on the circle we have
\[
\delta_{N+1}=\frac{2\pi}{N+1},\quad 2r_N=\frac{2\pi}{N}.
\]
Nevertheless, together with~\eqref{BP-estim}, these equalities give
Korneichuk's lower bound for $N=2n-1$ and Ruban's upper bound for $N=2n$.

\subsubsection*{Results for higher-dimensional spheres}
On $\mathbb S^m$ with $m\ge 2$, most results on approximation by spherical
polynomials in $\Pi_n$ give only the order of approximation. F.~Dai,
Z.~Ditzian, and Y.~Xu~\cite{DD08,DX13} developed direct and inverse theorems
for approximation by spherical polynomials. In particular, their results
imply the Jackson inequality
\[
E_n(f)\lesssim \omega_f\Bigl(\frac{1}{n}\Bigr),\quad n\ge1,
\]
which gives
\begin{equation}\label{E-omega-Sm}
E_n(H^\omega)\lesssim \omega(1/n).
\end{equation}

A.\,I.~Kamzolov~\cite{Ka89} obtained order estimates for the widths of
Sobolev classes on the sphere, and H.~Wang and S.~Tang~\cite{WT12} obtained
such estimates for Besov classes of generalized smoothness. For the classes
$H^\omega$ considered here, the order estimate follows directly from the
Babenko--Pichugov bounds~\eqref{BP-estim}. Indeed, it is well known that
\begin{equation}\label{eq:sphere-packing-covering}
\delta_{N+1}(\mathbb S^m)\asymp r_N(\mathbb S^m)\asymp N^{-1/m}, \quad
N\to\infty.
\end{equation}
Hence
\begin{equation}\label{eq:width-order}
d_N(H^\omega)\asymp \omega(N^{-1/m}).
\end{equation}

On the other hand,
\[
N_n=\dim\Pi_n =\binom{n+m}{m}+\binom{n+m-1}{m} \sim \frac{2}{m!}\,n^m, \quad
n\to\infty.
\]
Thus
\[
d_{N_n}(H^\omega) \asymp \omega\bigl((N_n)^{-1/m}\bigr) \asymp \omega(1/n).
\]
Since $d_{N_n}(H^\omega)\le E_n(H^\omega)$, it follows that
$E_n(H^\omega)\gtrsim\omega(1/n)$. Combining this with Jackson's upper bound,
we obtain
\begin{equation}\label{eq:approx-order}
E_n(H^\omega)\asymp\omega(1/n).
\end{equation}

\subsection{Main results}
Unless otherwise stated, $\Pi_n$, $H^\omega$, $E_n(H^\omega)$, and
$d_N(H^\omega)$ will refer to the sphere $\mathbb S^m$, $m\ge1$.

We first introduce the limiting Euclidean constant. Let
$H^\alpha(\mathbb R^m)$ denote the class of continuous real-valued functions
satisfying
\[
|f(u)-f(v)|\le |u-v|^\alpha,
\quad u,v\in\mathbb R^m.
\]
Let $\mathcal B_\tau^m$ be the class of entire functions $G$ of spherical
exponential type at most $\tau\ge0$ that are real-valued on $\mathbb R^m$ and
grow at most polynomially on $\mathbb R^m$. By the Paley--Wiener--Schwartz
theorem, the condition on the exponential type is equivalent to
\[
\supp\widehat G\subset\{\xi\in\mathbb R^m\colon |\xi|\le\tau\},
\]
where
\[
\widehat f(\xi)=\mathcal F(f)(\xi)
=\int_{\mathbb R^m}f(x)e^{-i\langle x,\xi\rangle}\,dx
\]
denotes the Fourier transform. For distributions in
$\mathcal{S}'(\mathbb{R}^{m})$, the Fourier transform is defined by duality.

Set
\begin{equation}\label{eq:A-alpha-m}
\mathcal A_{\alpha,m}= \sup_{f\in H^\alpha(\mathbb R^m)}\,
\inf_{\substack{G\in\mathcal B_1^m\\ f-G\in L^\infty(\mathbb R^m)}}\,
\|f-G\|_\infty.
\end{equation}

We have the following limit theorem.

\begin{thm}\label{thm:bernstein-sphere}
For $0<\alpha\le1$, we have
\[
\lim_{n\to\infty}n^\alpha E_n(H^\alpha) =\mathcal A_{\alpha,m}.
\]
\end{thm}

For $m=1$, Korneichuk's formula~\eqref{eq:Korneichuk} gives
\[
\mathcal A_{\alpha,1}=\frac{\pi^\alpha}{2}.
\]

M.\,I.~Ganzburg~\cite{Ga23} studied limit relations between sharp
approximation constants for periodic and Euclidean function classes and the
corresponding constants for approximation by entire functions of exponential
type. For Nikolskii constants, F.~Dai, D.\,V.~Gorbachev, and
S.~Tikhonov~\cite{DGT20} had previously established such a relation between
spherical polynomials and entire functions of spherical type.

The metric principle determines the optimal argument in Jackson's inequality
with the least concave majorant of the modulus of continuity. The limit
theorem gives the asymptotics of this argument. For $n\ge0$, set
\[
\widetilde t_n^* =\inf\,\Bigl\{t\in(0,\pi]\colon E_n(f)\le\frac12\,\widetilde\omega_f(t),\
\forall\,f\in C(\mathbb S^m)\Bigr\}.
\]

\begin{cor}\label{cor:sharp-Jackson}
For each $n\ge0$,
\[
\widetilde t_n^*=2E_n(H^1).
\]
In particular,
\[
\widetilde t_n^*\sim\frac{2\mathcal A_{1,m}}{n},
\quad n\to\infty.
\]
\end{cor}

\begin{rem}\label{rem-tn}
For the usual modulus of continuity, \eqref{omega-omega-tilde} and
Corollary~\ref{cor:sharp-Jackson} give the upper bound
\[
t_n^*=\inf\bigl\{t\in(0,\pi]\colon E_n(f)\le\omega_f(t),\ \forall f\in
C(\mathbb S^m)\bigr\} \le2E_n(H^1).
\]
Conversely, suppose the inequality holds for some $t$. For $f\in H^1$ we have
$\omega_f(t)\le t$, and taking the supremum over $H^1$ gives the lower bound.
Thus
\[
E_n(H^1)\le t_n^* \le2E_n(H^1).
\]
\end{rem}

\begin{defn}
A modulus $\omega$ is said to be regularly varying at zero with index
$\alpha\in[0,1]$ (see, e.g.,~\cite{BGT87}) if
\[
\omega(ct)\sim c^\alpha\omega(t),
\quad t\downarrow0,\quad \forall\,c>0.
\]
Equivalently, $\omega(t)=t^\alpha L(t)$, where $L$ is slowly varying at zero.
We will simply say that the modulus has index $\alpha$.
\end{defn}

Examples include the concave moduli of continuity given on $[0,\pi]$ by
\begin{equation}\label{omega-beta}
\omega(t)=t^\alpha\bigl(\log(A/t)\bigr)^\beta,\quad \omega(0)=0,
\end{equation}
and extended by a constant on $[\pi,\infty)$. Here either $0<\alpha<1$ and
$\beta\in\mathbb R$, or $\alpha=0$ and $\beta<0$. It suffices to assume that
\[
\log (A/\pi)\ge
\begin{cases}
\beta/\alpha, & \beta\ge0,\\
(1-\beta)/(1-\alpha), & \beta<0.
\end{cases}
\]

Set
\[
e_n(\omega)=E_n(H^\omega), \quad D_N(\omega)=d_N(H^\omega), \quad
N_n=\dim\Pi_n.
\]
We have the following comparison theorem.

\begin{thm}\label{thm:rv}
Let $\eta$ and $\nu$ be concave moduli with the same index $\alpha\in[0,1)$.
Then
\begin{align}
\frac{e_n(\eta)}{e_n(\nu)} &\sim \frac{\eta(1/n)}{\nu(1/n)}, \quad n\to\infty,
\label{eq:main-e}\\ \frac{D_N(\eta)}{D_N(\nu)} &\sim
\frac{\eta(N^{-1/m})}{\nu(N^{-1/m})}, \quad N\to\infty. \label{eq:main-D}
\end{align}
If $\alpha=0$, we also have
\begin{equation}\label{eq:sphere-slow}
e_n(\eta)
\sim D_{N_n}(\eta)
\sim\frac{1}{2}\,\eta(1/n).
\end{equation}
\end{thm}

For $\alpha=0$, Theorem~\ref{thm:rv} gives the exact asymptotics of both the
best approximation error $e_n(\eta)$ and the widths $D_{N_n}(\eta)$. The
asymptotics of the widths follow directly from the geometric
bounds~\eqref{BP-estim} and the slow variation of $\eta$.

The situation is different for positive indices.

\begin{cor}\label{cor:exact-E}
For a concave modulus $\omega$ of index $\alpha\in(0,1]$, we have
\[
E_n(H^\omega) \sim \frac12\,\omega\Bigl(\frac{(2\mathcal
A_{\alpha,m})^{1/\alpha}}{n}\Bigr).
\]
\end{cor}

For $0<\alpha<1$, this follows from Theorem~\ref{thm:rv} with
$\nu(t)=t^\alpha$ and from Theorem~\ref{thm:bernstein-sphere}. We treat the
endpoint case $\alpha=1$ separately.

For widths we obtain the following results.

\begin{cor}\label{cor:width-main}
Let $\omega(t)=t^\alpha L(t)$ be a concave modulus of index $0<\alpha\le1$.
Then for $0<\alpha<1$,
\begin{equation}\label{eq:width-transfer-main}
d_N(H^\omega) \sim L(N^{-1/m})d_N(H^\alpha).
\end{equation}
For $\alpha=1$,
\begin{equation}\label{eq:width-endpoint-upper}
d_N(H^\omega) \le(1+o(1))L(N^{-1/m})d_N(H^1).
\end{equation}
Moreover, for $0<\alpha\le1$,
\begin{equation}\label{eq:width-A-upper}
\limsup_{N\to\infty} \frac{d_N(H^\omega)}{\omega(N^{-1/m})}\le
\Bigl(\frac{2}{m!}\Bigr)^{\alpha/m} \mathcal A_{\alpha,m}.
\end{equation}
\end{cor}

\begin{rem}
The sphere $\mathbb S^m$ is an example of a compact two-point homogeneous
space. Up to scaling, the other spaces in this class are the real, complex,
and quaternionic projective spaces and the Cayley projective plane. Order
estimates for approximation and widths are known for these spaces. The proof
of the comparison theorem uses the special structure of the sphere mainly
through the Poisson semigroup and its action on spherical harmonics. The
corresponding harmonic decompositions on compact two-point homogeneous spaces
suggest that analogous sharp asymptotic results may hold there.
\end{rem}

\subsection{Further notation}
Let $(M,\rho)$ be a metric space, $\omega$ a nonnegative function on
$[0,\infty)$, and $f$ a function on $M$. We define the H\"older constant
$[f]_{H^\omega}$ to be the least constant $L\ge0$ such that
\[
|f(x)-f(y)|\le L\,\omega(\rho(x,y)),\quad x,y\in M;
\]
if no such constant exists, we set $[f]_{H^\omega}=+\infty$. We define the
oscillation of $f$ by
\[
\osc_M f=\sup_{x,y\in M}|f(x)-f(y)|\in [0,\infty];
\]
we write $\mathcal M_b(M)$ for the set of finite real Borel measures $\mu$
on~$M$ and $\|\mu\|$ for the total variation of such a measure. For a
function~$f$ and $R>0$, set
\[
\clip_R f=\max\,\{-R,\min\,\{f,R\}\},
\]
where the maximum and minimum are taken pointwise. We write $\mathbf1$ for
the function identically equal to one. The product
$u\cdot v=\sum_{j=1}^{m+1}u_jv_j$ for $u,v\in\mathbb C^{m+1}$ is the complex
bilinear extension of the Euclidean inner product, and
$|u|=\bigl(\sum_{j=1}^{m+1}|u_j|^2\bigr)^{1/2}$.

\section{Proof of Theorem~\ref{thm:bernstein-sphere} (the limit theorem)}
\label{sec:bernstein-limit}

\subsection{Properties of the constant $\mathcal A_{\alpha,m}$}
Let $\mathcal A^b_{\alpha,m}$ denote the quantity in~\eqref{eq:A-alpha-m}
with the supremum taken only over bounded functions in
$H^\alpha(\mathbb
R^m)$.

\begin{lem}\label{lem:A-bounded}
The constant $\mathcal A_{\alpha,m}$ is finite and
\[
\mathcal A^b_{\alpha,m}=\mathcal A_{\alpha,m}.
\]
For entire functions of type $\tau>0$, the corresponding constant is
$\tau^{-\alpha}\mathcal A_{\alpha,m}$.
\end{lem}

\begin{proof}
Choose $\varphi\in C_c^\infty(B_{1/2}^m)\setminus \{0\}$, set
$h=\mathcal F^{-1}\varphi$, and let
\[
K(u)=\frac{|h(u)|^2}{\int_{\mathbb R^m}|h(v)|^2\,dv}.
\]
Then $K\in \mathcal{S}(\mathbb{R}^{m})$ is nonnegative,
$\int_{\mathbb R^m}K=1$, and $\supp\widehat K\subset\overline{B_1^m}$.

Let $f\in H^\alpha(\mathbb R^m)$. Since $|f(u)|\le |f(0)|+|u|^\alpha$, the
function $f$ has at most polynomial growth and hence defines a tempered
distribution. Thus the convolution $f*K$ is well defined and
$\widehat{f*K}=\widehat f\,\widehat K$ in the sense of distributions. It
follows that
\[
\supp\widehat{f*K}\subset\supp\widehat K
\subset\overline{B_1^m},
\]
and the Paley--Wiener--Schwartz theorem gives $f*K\in\mathcal B_1^m$.
Finally,
\[
\|f-f*K\|_\infty
\le
\int_{\mathbb R^m}|u|^\alpha K(u)\,du<\infty.
\]

Thus $f*K$ is an admissible approximant in the definition of
$\mathcal
A_{\alpha,m}$, which proves that this constant is finite.

Clearly, $\mathcal A^b_{\alpha,m}\le\mathcal A_{\alpha,m}$. To prove the
reverse inequality, normalize $f\in H^\alpha(\mathbb R^m)$ by requiring that
$f(0)=0$ and set $f_R=\clip_R(f)$, $R\in \mathbb{N}$. Choose
$G_R\in\mathcal B_1^m$ so that
\[
\|f_R-G_R\|_\infty
\le\mathcal A^b_{\alpha,m}+R^{-1}.
\]
Since $|f_R(u)|\le|u|^\alpha$, we have, uniformly in $R$,
\begin{equation}\label{eq:G-real-growth}
|G_R(u)|
\le |u|^\alpha+\mathcal A^b_{\alpha,m}+1.
\end{equation}
Fix a function $\kappa\in\mathcal S(\mathbb R^m)$ such that
$\widehat\kappa=1$ in a neighborhood of $\overline{B_1^m}$. The spectral
condition gives $G_R=\kappa*G_R$. By~\eqref{eq:G-real-growth}, all
derivatives of $G_R$ are uniformly bounded on each compact set. A diagonal
argument gives a subsequence converging in
$C^\infty_{\mathrm{loc}}(\mathbb R^m)$ to a function $G$.
Estimate~\eqref{eq:G-real-growth} also gives convergence in
$\mathcal
S'(\mathbb{R}^{m})$, so $\supp\widehat G\subset\overline{B_1^m}$.
Passing to the limit for each $u$, we obtain
\[
|f(u)-G(u)|\le\mathcal A^b_{\alpha,m}.
\]
Hence $\mathcal A_{\alpha,m}\le\mathcal A^b_{\alpha,m}$. The assertion for
type $\tau$ follows by the change of variables $u\mapsto\tau u$.
\end{proof}

\subsection{Transferring an entire function to the sphere}
For $p\in\mathbb S^m$, choose a rotation $\mathrm R_p\in SO(m+1)$ such that
$\mathrm R_p e_{m+1}=p$. Then $\mathrm R_p e_1,\ldots,\mathrm R_p e_m$ form
an orthonormal basis of the subspace
\[
p^\perp=\{x\in\mathbb R^{m+1}\colon \langle x,p\rangle=0\}.
\]
We write the orthogonal projection onto $p^\perp$ in coordinates as
\[
\operatorname{pr}_p z =(z\cdot \mathrm R_p e_1,\ldots,z\cdot \mathrm R_p e_m),
\quad z\in\mathbb C^{m+1}.
\]

\begin{lem}\label{lem:entire-to-sphere}
For each $p\in\mathbb S^m$ and $a\in(0,1)$, there are constants $C,c>0$
depending only on $a$ and $m$ such that for $N\ge1$, $0\le\tau\le aN$, and
$G\in\mathcal B_\tau^m\cap L^\infty(\mathbb R^m)$ we have
\begin{equation}\label{eq:entire-to-sphere}
\inf_{P\in\Pi_N} \|G(\pr_p\Cdot)-P\|_{C(\mathbb S^m)} \le
C\|G\|_{\infty}e^{-cN}.
\end{equation}
\end{lem}

\begin{proof}
Set $H=G(\pr_p \Cdot)$ and $M=\|G\|_\infty$. For $t>0$, define the complex
spherical mean operator by
\[
(A_tH)(x)=\int_{\mathbb S^{m-1}} H\bigl(x\cosh t+i\mathrm R_x\xi'\sinh
t\bigr)\,d\sigma_{m-1}(\xi), \quad x\in\mathbb S^m,
\]
where $\xi'=(\xi_1,\ldots,\xi_m,0)$. Since $\pr_p$ is an orthogonal
projection, we have
\[
|\!\pr_p (\mathrm R_x\xi')|\le |\mathrm R_x\xi'|=|\xi'|=|\xi|=1.
\]
Thus the standard estimate
\[
|G(u+iv)|\le \|G\|_\infty e^{\tau|v|}
\]
gives
\[
\bigl|H(x\cosh t+i\mathrm R_x\xi'\sinh t)\bigr|\le M e^{\tau\sinh t}.
\]
Hence
\begin{equation}\label{eq:complex-mean}
\|A_tH\|_\infty\le Me^{\tau\sinh t}.
\end{equation}

Let $\proj_k$ be the orthogonal projection onto the space of spherical
harmonics~$\mathcal H_k$. For $m\ge1$, we have
\begin{equation}\label{eq:mean-multiplier}
\proj_k(A_tH)=R_k^m(\cosh t)\proj_kH,
\end{equation}
where $R_k^m$ are the normalized Jacobi polynomials defined by
\[
R_k^m(t)=\frac{P_k^{(m/2-1,m/2-1)}(t)}
{P_k^{(m/2-1,m/2-1)}(1)}.
\]
For polynomials, we obtain~\eqref{eq:mean-multiplier} by analytically
continuing the formula for the action of the spherical mean operator on
spherical harmonics~\cite[Sec.~2.1]{DX13} to imaginary angles. For the entire
function $H$, we pass to the limit using the uniform convergence of its
Taylor polynomials on compact subsets of the complex quadric $z\cdot z=1$.

Set $\lambda=(m-1)/2$. For $m\ge2$, substituting $\theta=it$ in the integral
representation of the Gegenbauer polynomials~\cite[18.10.4]{DLMF} and
changing variables, we obtain
\[
R_k^m(\cosh t)
=\frac{\Gamma(\lambda+1/2)}{\sqrt{\pi}\,\Gamma(\lambda)}\int_{-1}^1 (\cosh
t+s\sinh t)^k(1-s^2)^{\lambda-1}\,ds.
\]
For $k\ge1$, restricting the integral to the interval $1-k^{-1}\le s\le1$
gives $R_k^m(\cosh t)\ge c_{m,t} k^{-\lambda}e^{kt}$. For $m=1$, we have
$R_k^m(\cosh t)=\cosh(kt)\ge e^{kt}/2$. Including the case $k=0$ and
adjusting the constant if necessary, we obtain, for all $m\ge1$ and $k\ge0$,
\begin{equation}\label{eq:ak-lower}
R_k^m(\cosh t)\ge c_{m,t}(1+k)^{-\lambda}e^{kt}.
\end{equation}

By the addition formula for spherical harmonics,
\[
\|\!\proj_k\|_{C(\mathbb S^m)\to C(\mathbb S^m)} \le \dim\mathcal H_k \le
C_m(1+k)^{m-1}.
\]
Together with~\eqref{eq:complex-mean}, \eqref{eq:mean-multiplier},
and~\eqref{eq:ak-lower}, this gives
\[
\|\!\proj_kH\|_\infty
\le C_{m,t}M(1+k)^{3(m-1)/2}e^{\tau\sinh t-kt}.
\]
Thus the series $\sum_{k=0}^\infty\proj_kH$ converges absolutely and
uniformly on $\mathbb S^m$. Its sum is $H$, since the partial sums converge
to $H$ in $L^2(\mathbb S^m)$. Hence for $P_N=\sum_{k=0}^N\proj_kH$ we have
\[
\|H-P_N\|_\infty \le C_{m,t}M(1+N)^{3(m-1)/2}e^{\tau\sinh t-Nt}.
\]
Since $\tau\le aN$ and $a<1$, we can fix $t>0$ so small that $a\sinh t<t$.
Then $\tau\sinh t-Nt\le -(t-a\sinh t)N$, so the exponential absorbs the
polynomial factor and we obtain~\eqref{eq:entire-to-sphere}.
\end{proof}

\subsection{Upper bound for the limit superior}
Let $0<\alpha\le1$ and $H^\alpha=H^\alpha(\mathbb
S^m)$. We first show that
\begin{equation}\label{eq:limit-upper}
\limsup_{n\to\infty} n^\alpha E_n(H^\alpha)
\le \mathcal A_{\alpha,m}.
\end{equation}

Fix $r\in(0,1)$. Cover the sphere by finitely many caps $U_j$ centered at
$p_j\in\mathbb S^m$, $j=1,\ldots,J$, parametrized by the orthographic
coordinates
\[
X_j(u)=\mathrm R_{p_j}u' +\sqrt{1-|u|^2}\,p_j, \quad
u'=(u_1,\ldots,u_m,0),\quad u\in B_r^m.
\]
Choose a smooth nonnegative partition of unity $\{\psi_j\}$ subordinate to
this cover such that
\[
\supp\psi_j\subset X_j(B_r^m).
\]
We fix the caps $U_j$ and the functions $\psi_j$ so that they depend only on
$r$ and $m$.

Take any $f\in H^\alpha$ and fix a point $x_0\in\mathbb
S^m$. Replacing
$f(x)$ by $f(x)-f(x_0)$, we may assume that $f(x_0)=0$. This leaves $E_n(f)$
unchanged since the constants belong to $\Pi_n$. Then $\rho(x,x_0)\le\pi$
implies $\|f\|_\infty\le\pi^\alpha$.

The differential of $X_j$ has norm at most $L_r=(1-r^2)^{-1/2}$. Thus for
$u,v\in B_r^m$,
\[
\rho\bigl(X_j(u),X_j(v)\bigr)\le L_r|u-v|,
\]
and, since $f\in H^\alpha$,
\[
|f(X_j(u))-f(X_j(v))|
\le L_r^\alpha |u-v|^\alpha.
\]
Hence the H\"older constant of $f\circ X_j$ on $B_r^m$ is at most
$L_r^\alpha$. We extend $f\circ X_j$ to all of $\mathbb R^m$ by McShane's
theorem~\cite{Mc34}, using $|u-v|^\alpha$ as the metric. The extension
$\widetilde F_j$ has the same H\"older constant. Now set
$F_j=\clip_{\pi^\alpha}(\widetilde F_j)$. Since $\|f\|_\infty\le\pi^\alpha$,
this leaves the values on $B_r^m$ unchanged and does not increase the
H\"older constant. Thus
\[
F_j=f\circ X_j \quad \text{on $B_r^m$},\quad \|F_j\|_\infty\le\pi^\alpha,\quad
F_j\in L_r^{\alpha}H^\alpha(\mathbb R^m).
\]

Let $\varepsilon\in(0,1)$, $\delta>0$, and $\tau_n=(1-\varepsilon)n$. By
Lemma~\ref{lem:A-bounded}, there are bounded functions
$G_{j,n}\in\mathcal
B_{\tau_n}^m$ such that
\[
\|F_j-G_{j,n}\|_\infty\le L_r^\alpha(\mathcal
A_{\alpha,m}+\delta)\tau_n^{-\alpha}.
\]
Moreover,
\[
\|G_{j,n}\|_\infty \le \|F_j\|_\infty+\|F_j-G_{j,n}\|_\infty \le \pi^\alpha+
L_r^\alpha(\mathcal A_{\alpha,m}+\delta)\tau_n^{-\alpha}=
\pi^\alpha+O(n^{-\alpha})
\]
uniformly in $f$ and $j$. On the whole sphere, define
\[
H_{j,n}(x)=G_{j,n}(\pr_{p_j}x).
\]
On the support of $\psi_j$ we have $x=X_j(\pr_{p_j}x)$, and hence
\begin{equation}\label{eq:local-glue}
\biggl\|f-\sum_{j}\psi_jH_{j,n}\biggr\|_\infty \le L_r^\alpha(\mathcal
A_{\alpha,m}+\delta) ((1-\varepsilon)n)^{-\alpha}.
\end{equation}

Let $\ell_n=\lfloor\sqrt n\rfloor$ and $N'_n=n-\ell_n$, and fix
$a\in(1-\varepsilon,1)$. Since
\[
\frac{\tau_n}{N'_n}
=
\frac{(1-\varepsilon)n}{n-\ell_n}
\to1-\varepsilon<a,
\]
for all sufficiently large $n$ we have $\tau_n\le aN'_n$. By
Lemma~\ref{lem:entire-to-sphere}, there are polynomials
$P_{j,n}\in\Pi_{N'_n}$ such that
\[
\|H_{j,n}-P_{j,n}\|_\infty\le Ce^{-cn}, \quad
\|P_{j,n}\|_\infty\le C.
\]
We approximate the fixed functions $\psi_j$ by the polynomials
\[
Q_{j,n}=\sum_{k\le\ell_n}\proj_k\psi_j\in\Pi_{\ell_n}.
\]
Let $\Delta_0$ denote the Laplace--Beltrami operator on $\mathbb S^m$. For
all integers $s\ge1$ and $k\ge1$, we have
\[
\proj_k\psi_j =\bigl(k(k+m-1)\bigr)^{-s}
\proj_k\bigl((-\Delta_0)^s\psi_j\bigr).
\]
Hence for sufficiently large $s$,
\begin{equation}\label{eq:partition-tail}
\|\psi_j-Q_{j,n}\|_\infty \le C_{j,s}\ell_n^{m-2s}=o(n^{-\alpha}).
\end{equation}
Since $\Pi_a\Pi_b\subset\Pi_{a+b}$ and $\ell_n+N'_n=n$, the products
$Q_{j,n}P_{j,n}$ belong to $\Pi_n$.

The polynomial
\[
P_n=\sum_jQ_{j,n}P_{j,n}
\]
therefore belongs to $\Pi_n$.
From~\eqref{eq:local-glue}--\eqref{eq:partition-tail} we obtain, uniformly in
$f\in H^\alpha$,
\[
\|f-P_n\|_\infty
\le L_r^\alpha(\mathcal A_{\alpha,m}+\delta)
(1-\varepsilon)^{-\alpha}n^{-\alpha}+o(n^{-\alpha}).
\]
First let $n$ tend to infinity and then let $r$, $\varepsilon$, and $\delta$
tend to zero. This gives~\eqref{eq:limit-upper}.

\subsection{Lower bound for the limit inferior}
For $0<\alpha\le1$ and $H^\alpha=H^\alpha(\mathbb
S^m)$, we now prove that
\begin{equation}\label{eq:limit-lower}
\mathcal A_{\alpha,m} \le\liminf_{n\to\infty}n^\alpha E_n(H^\alpha).
\end{equation}

By Lemma~\ref{lem:A-bounded}, it suffices to consider bounded functions
$f\in H^\alpha(\mathbb R^m)$. Fix such a function and take the pole
$p=e_{m+1}$. Choosing $\mathrm R_{p}=I$, we have
\[
\pr_{p}x=(x_1,\ldots,x_m).
\]
Set
\[
f_n(x)=n^{-\alpha}f\bigl(n\pr_{p}x\bigr), \quad x\in\mathbb S^m.
\]
Since for $x,y\in\mathbb S^m$ we have
\[
|\!\pr_p x-\pr_p y| \le |x-y| =2\sin\frac{\rho(x,y)}{2} \le \rho(x,y),
\]
it follows that $f_n\in H^\alpha$ with no increase in the H\"older constant.

Passing to a subsequence, we may assume that
\[
n^\alpha E_n(H^\alpha)\to A=\liminf_{k\to\infty}k^\alpha E_k(H^\alpha)<\infty.
\]
Choose $P_n\in\Pi_n$ so that
\[
\|f_n-P_n\|_\infty
\le E_n(H^\alpha)+o(n^{-\alpha}),
\]
and set $Q_n=n^\alpha P_n$. Then
\begin{equation}\label{eq:Qn-bounded}
\|Q_n\|_{C(\mathbb S^m)}\le M
\end{equation}
with a constant independent of $n$.

If $Z=a+ib\in\mathbb C^{m+1}$ and $Z\cdot Z=1$, then $a\perp b$ and
$|a|^2-|b|^2=1$. Thus
\[
Z=x\cosh t+iv\sinh t, \quad x\perp v, \quad |x|=|v|=1, \quad t=\arsinh|b|.
\]
The restriction $Q_n(x\cos\theta+v\sin\theta)$ is a trigonometric polynomial
of degree at most $n$. The standard growth estimate for trigonometric
polynomials,
\[
|T(\theta+i\eta)|\le \|T\|_\infty e^{n|\eta|}, \quad T\in\Pi_n(\mathbb S^1),
\]
together with~\eqref{eq:Qn-bounded}, yields
\begin{equation}\label{eq:complex-polynomial}
|Q_n(Z)| \le M\exp\bigl(n\arsinh|\!\Im Z|\bigr).
\end{equation}

On the expanding domains
\[
\Omega_n=\{z\in\mathbb C^m\colon |z|<n/2\}
\]
set
\[
Z_n(z)= \Bigl(\frac{z}{n}, \sqrt{1-\frac{z\cdot z}{n^2}}\,\Bigr), \quad
q_n(z)=Q_n(Z_n(z)),
\]
where we take the branch of the square root that equals $1$ at the origin.
Since for $z\in\Omega_n$ we have
\[
\Bigl|\frac{z\cdot z}{n^2}\Bigr| \le \frac{|z|^2}{n^2}<\frac14,
\]
this branch is well defined on $\Omega_n$.

For each fixed compact set $K\subset\mathbb C^m$ we have, uniformly for
$z\in K$,
\[
\sqrt{1-\frac{z\cdot z}{n^2}}
=
1-\frac{z\cdot z}{2n^2}+O_K(n^{-4}),
\]
whence
\[
\Im \sqrt{1-\frac{z\cdot z}{n^2}}
=O_K(n^{-2}).
\]
Thus
\[
n|\!\Im Z_n(z)|\to|\!\Im z|
\]
uniformly on $K$. Since $|\!\Im Z_n(z)|=O_K(n^{-1})$, we also have
\[
n\arsinh|\!\Im Z_n(z)|\to|\!\Im z|
\]
uniformly on $K$.

By~\eqref{eq:complex-polynomial}, the functions $q_n$ form a normal family.
Taking a diagonal subsequence, we obtain a locally uniform limit $G$
satisfying
\[
|G(z)|\le Me^{|\!\Im z|}.
\]
Moreover, for real $u$ in the domain of $q_n$ we have $|q_n(u)|\le M$.
Passing to the limit, we obtain
\[
|G(u)|\le M,\quad u\in\mathbb R^m.
\]
Thus $G\in\mathcal B_1^m$ and $G$ is real-valued on $\mathbb R^m$.

For real $u$ and $n>2|u|$, we have $Z_n(u)\in\mathbb S^m$ and
$n\pr_pZ_n(u)=u$. Hence
\[
|f(u)-q_n(u)| \le n^\alpha E_n(H^\alpha)+o(1).
\]

Passing to the limit gives $\|f-G\|_\infty\le A$. Taking the supremum over
all bounded $f\in H^\alpha(\mathbb R^m)$ and applying
Lemma~\ref{lem:A-bounded}, we obtain~\eqref{eq:limit-lower}. The
bounds~\eqref{eq:limit-upper} and~\eqref{eq:limit-lower} prove
Theorem~\ref{thm:bernstein-sphere}.

\section{The metric principle and intermediate
approximation}\label{sec:basic}

Following~\cite{Go01}, we give a direct proof of the metric principle for
passing from the Lipschitz class to a class with a prescribed concave modulus
of continuity. This proof works for arbitrary metric spaces. The argument in
the introduction using the Peetre--Brudnyi $K$-functional assumes
compactness. For compact spaces we also give a proof based on
Kantorovich--Rubinstein duality and Jensen's inequality.

\subsection{The metric principle}
Let $(M,\rho)$ be a metric space and let
\[
H^\omega= \bigl\{f\in C(M)\colon |f(x)-f(y)|\le \omega(\rho(x,y)),\ x,y\in M
\bigr\}.
\]
For $f\in C(M)$ and $F\subset C(M)$, set
\[
\dist(f,F)=\inf_{g\in F}\|f-g\|_\infty,
\]
where the infimum is taken over those $g$ for which $f-g$ is bounded, and for
$A\subset
C(M)$ set
\[
E(A,F)=\sup_{f\in A}\,\dist(f,F).
\]
If $M$ is compact, then
\[
d_N(H^\omega)= \inf_{\substack{F\subset C(M)\\ \dim F\le N}} E(H^\omega,F).
\]

\begin{prop}\label{prop:basic}
Let $\omega$ be a concave modulus and let $F\subset C(M)$ be a linear
subspace such that $e=E(H^1,F)<\infty$. Then
\begin{equation}\label{eq:basic-F}
E(H^\omega,F) \le\frac{1}{2}\,\omega(2e).
\end{equation}
If $M$ is compact, then for every $N\ge1$,
\begin{equation}\label{eq:basic-width}
d_N(H^\omega) \le\frac{1}{2}\,
\omega\bigl(2d_N(H^1)\bigr).
\end{equation}
\end{prop}

\begin{proof}
We begin with a simple lemma. Here $\overline F$ denotes the closure in the
topology of uniform convergence on $M$.

\begin{lem}\label{lem:constants-F}
If $e<\infty$, then $\dist(\mathbf1,F)=0$, or equivalently
$\mathbf1\in\overline F$, and
\[
2e\le\diam M.
\]
\end{lem}

Indeed, since $c\mathbf1\in H^1$ and
$\dist(c\mathbf1,F)=|c|\dist(\mathbf1,F)$, the assumption $e<\infty$ implies
$\dist(\mathbf1,F)=0$. Thus all constant functions belong to $\overline
F$,
and
\[
e\le \sup_{f\in H^1}\inf_{c\in\mathbb R}\|f-c\|_\infty =\frac12\sup_{f\in
H^1}\osc_M f \le\frac12\diam M.
\]

Now fix $f\in H^\omega$ and $t>0$. Let $K\ge0$ be the slope of a supporting
line to the graph of~$\omega$ at~$t$, so that
\[
\omega(s)\le\omega(t)+K(s-t),\quad s\ge0.
\]
Set
\[
\Delta_f(K)
=\frac{1}{2}\sup_{x,y\in M}
\bigl(|f(x)-f(y)|-K\rho(x,y)\bigr).
\]
Then
\[
0\le\Delta_f(K)
\le\frac{1}{2}\,\bigl(\omega(t)-Kt\bigr).
\]
Consider the function
\[
g_K(x)
=\inf_{y\in M}\{f(y)+K\rho(x,y)\}+\Delta_f(K).
\]
The triangle inequality gives $[g_K]_{H^1}\le K$, and by the definition of
$\Delta_f(K)$ we have
\[
f(x)-2\Delta_f(K) \le\inf_{y\in M}\,\{f(y)+K\rho(x,y)\} \le f(x).
\]
Hence
\[
\|f-g_K\|_\infty\le\Delta_f(K).
\]
If $K>0$, then $K^{-1}g_K$ belongs to $H^1$, so
\[
\dist(g_K,F)\le Ke.
\]
If $K=0$, then $g_K$ is constant, and the same bound follows from
$\dist(\mathbf1,F)=0$. Thus
\[
\dist(f,F) \le\frac{1}{2}\,\bigl(\omega(t)-Kt\bigr)+Ke.
\]
If $e>0$, take $t=2e$. If $e=0$, let $t$ tend to zero. This
proves~\eqref{eq:basic-F}.

Suppose that $M$ is compact. To prove~\eqref{eq:basic-width}, fix
$\varepsilon>0$ and choose a subspace $F_\varepsilon$,
$\dim F_\varepsilon\le N$, such that
\[
E(H^1,F_\varepsilon) \le d_N(H^1)+\varepsilon.
\]
Applying~\eqref{eq:basic-F} and letting $\varepsilon$ tend to zero, we
obtain~\eqref{eq:basic-width}.
\end{proof}

\subsection{A proof by optimal transport for compact $M$}
Let $F$ satisfy the assumptions of Proposition~\ref{prop:basic}.
If $\mu\in\mathcal M_b(M)$ and
\[
\int_M g\,d\mu=0,\quad \forall\,g\in F,
\]
we write $\mu\bot F$. For such a measure we have $\mu(M)=0$, since the
functional $g\mapsto\int_M g\,d\mu$ is continuous and
$\mathbf1\in\overline F$ by Lemma~\ref{lem:constants-F}. Thus in the Jordan
decomposition $\mu=\mu^+-\mu^-$ the positive measures $\mu^\pm$ have the same
mass $\|\mu\|/2$, since
\[
\mu^+(M)=\mu^-(M),\quad \|\mu\|=\mu^+(M)+\mu^-(M).
\]
The Wasserstein distance of order one between $\mu^+$ and $\mu^-$ is
therefore well defined and is given by
\[
W_1(\mu^+,\mu^-)= \inf_{\gamma\in\Gamma(\mu^+,\mu^-)} \int_{M\times
M}\rho(x,y)\,d\gamma(x,y),
\]
where $\Gamma(\mu^+,\mu^-)$ is the set of transport plans $\gamma$ with
marginals $\gamma(\Cdot\times M)=\mu^+$ and $\gamma(M\times \Cdot)=\mu^-$
(see~\cite{Vi09}).

Let $\mathcal P(M)\subset\mathcal M_b(M)$ be the set of probability measures.

\begin{lem}\label{lem:transport-duality}
We have the duality formula
\begin{equation}\label{eq:dual-measure}
E(H^\omega(M),F)= \sup_{\substack{\mu\in\mathcal M_b(M)\\ \mu\bot F,\
\|\mu\|\le1}} \sup_{f\in H^\omega(M)}\,\biggl|\int_M f\,d\mu\biggr|.
\end{equation}
The outer supremum may be taken over measures of the form
$\mu=(\nu^+-\nu^-)/2$, where $\nu^\pm\in\mathcal P(M)$ and
$(\nu^+-\nu^-)\bot F$. In particular,
\begin{equation}\label{eq:H1-transport-duality}
E(H^1(M),F)= \frac12\sup_{\substack{\nu^\pm\in\mathcal P(M)\\ (\nu^+-\nu^-)\bot
F}} W_1(\nu^+,\nu^-).
\end{equation}
\end{lem}

\begin{proof}
Formula~\eqref{eq:dual-measure} follows from the Hahn--Banach theorem and the
Riesz representation theorem. For an admissible measure $\mu$, set
$\nu^\pm=2\mu^\pm+(1-\|\mu\|)\sigma$, where $\sigma$ is any probability
measure on $M$. Then $\nu^\pm\in\mathcal P(M)$ and $\mu=(\nu^+-\nu^-)/2$.
Conversely, for any such pair $\nu^\pm$, the measure $\mu=(\nu^+-\nu^-)/2$
satisfies $\mu\bot F$ and $\|\mu\|\le1$.
Formula~\eqref{eq:H1-transport-duality} now follows from
Kantorovich--Rubinstein duality~\cite{Vi09}.
\end{proof}

We now prove~\eqref{eq:basic-F} in Proposition~\ref{prop:basic}. Set
$e=E(H^1(M),F)$. For any pair of probability measures $\nu^\pm$ satisfying
$(\nu^+-\nu^-)\bot F$, it follows from~\eqref{eq:H1-transport-duality} that
\[
W_1(\nu^+,\nu^-)\le2e.
\]
Let $\gamma\in\Gamma(\nu^+,\nu^-)$ be an optimal transport plan. Then
$\gamma$ is a probability measure. For $f\in H^\omega(M)$, Jensen's
inequality for the concave modulus $\omega$ gives
\begin{align*}
\biggl|\int_M f\,d(\nu^+-\nu^-)\biggr|
&\le \int_{M\times M}\omega(\rho(x,y))\,d\gamma(x,y)\\
&\le \omega\biggl(\int_{M\times M}\rho(x,y)\,d\gamma(x,y)\biggr)\\
&=\omega\bigl(W_1(\nu^+,\nu^-)\bigr)\le\omega(2e).
\end{align*}
Taking the supremum over $f$ and $\nu^\pm$ in~\eqref{eq:dual-measure} and
using Lemma~\ref{lem:transport-duality}, we obtain~\eqref{eq:basic-F}.

\section{Proof of Theorem~\ref{thm:rv} (the comparison
theorem)}\label{sec:sphere}

We first consider the case $\alpha=0$. The Babenko--Pichugov
bounds~\eqref{BP-estim}, the estimates~\eqref{eq:sphere-packing-covering},
and the slow variation of $\eta$ give
\[
D_N(\eta)\sim\frac12\,\eta(N^{-1/m}).
\]
Moreover, Proposition~\ref{prop:basic} and~\eqref{E-omega-Sm} give
\[
D_{N_n}(\eta)\le e_n(\eta)
\le\frac12\,\eta\Bigl(\frac{2C_m}{n}\Bigr).
\]
Since $N_n\sim(2/m!)n^m$, it follows that
\[
e_n(\eta)\sim D_{N_n}(\eta)\sim\frac12\,\eta(1/n).
\]
Applying these relations to $\eta$ and $\nu$, we obtain~\eqref{eq:main-e},
\eqref{eq:main-D}, and~\eqref{eq:sphere-slow}.

Throughout the rest of the proof we assume that $0<\alpha<1$. For any concave
regularly varying modulus $\omega$ of index $\alpha$, \eqref{eq:width-order}
and~\eqref{eq:approx-order} give
\begin{equation}\label{eq:orders}
e_n(\omega)\asymp\omega(1/n),\quad
D_N(\omega)\asymp\omega(N^{-1/m}).
\end{equation}

\subsection{Smoothing on the sphere}

For any regularly varying modulus $\omega$ of index $0<\alpha<1$, Potter's
bounds~\cite[Theorem~1.5.6]{BGT87} imply
\begin{equation}\label{eq:integral-RV}
\int_0^t\frac{\omega(u)}{u}\,du \le C\omega(t), \quad
t\int_t^\pi\frac{\omega(u)}{u^2}\,du \le C\omega(t), \quad 0<t\le\pi.
\end{equation}

For $s>0$, consider the Poisson integral operator
\[
\mathcal P_sf(x)= \int_{\mathbb S^m}K_s(x,y)f(y)\,d\sigma_m(y),
\]
with positive kernel
\[
K_s(x,y)= \frac{1-e^{-2s}} {\bigl(1-2e^{-s}\langle
x,y\rangle+e^{-2s}\bigr)^{(m+1)/2}},
\]
so that $\mathcal P_s\mathbf 1=\mathbf 1$. By~\cite[Sec.~2.2]{DX13},
\[
\mathcal P_sY=e^{-ks}Y,\quad Y\in\mathcal H_k.
\]
In particular, $\mathcal P_s\mathcal P_t=\mathcal P_{s+t}$. Thus, with
$\mathcal
P_0=I$, the operators $\{\mathcal P_s\}_{s\ge0}$ form the standard
Poisson semigroup on the sphere.

\begin{lem}\label{lem:smoothing}
Let $\eta$ be a concave regularly varying modulus of index $0<\alpha<1$. Then
for all sufficiently small $s>0$, all $f\in H^\eta$, and all
$v\in
C(\mathbb S^m)$, we have
\begin{align}
[\mathcal P_sf]_{H^\eta} &\le[f]_{H^\eta}, \label{eq:contraction}\\
\|(I-\mathcal P_s)f\|_\infty &\lesssim \eta(s)[f]_{H^\eta}, \label{eq:smoothing-error}\\
[\mathcal P_sf]_{H^1} &\lesssim \frac{\eta(s)}{s}\,[f]_{H^\eta}, \label{eq:smoothing-gradient}\\
[\mathcal P_sv]_{H^\eta} &\lesssim \frac{1}{\eta(s)}\,\|v\|_\infty. \label{eq:smoothing-C}
\end{align}
\end{lem}

\begin{proof}
Let $x,y\in\mathbb S^m$ and $t=\rho(x,y)$. Choose a rotation $U\in SO(m+1)$
through the angle $t$ in the plane $\operatorname{span}\{x,y\}$ that takes
$x$ to $y$ and acts as the identity on the orthogonal complement of this
plane. If $y=-x$, choose any two-dimensional plane containing $x$. Then
\[
\rho(z,Uz)\le t,\quad z\in\mathbb S^m.
\]
Invariance of the kernel gives
\[
\mathcal P_sf(y)-\mathcal P_sf(x)= \int_{\mathbb S^m}
K_s(x,z)\bigl(f(Uz)-f(z)\bigr)\,d\sigma_m(z),
\]
which proves~\eqref{eq:contraction}.

For $0<s<1$ and $t=\rho(x,y)$, we have
\begin{equation}\label{eq:kernel-bounds}
K_s(x,y)\lesssim \frac{s}{(s^2+t^2)^{(m+1)/2}}, \quad
|\nabla_xK_s(x,y)|\lesssim \frac{st}{(s^2+t^2)^{(m+3)/2}}.
\end{equation}
Passing to geodesic polar coordinates centered at $x$ and using the bound
$\sin^{m-1}t\le t^{m-1}$, we obtain from~\eqref{eq:kernel-bounds}
and~\eqref{eq:integral-RV} that
\[
\|(I-\mathcal P_s)f\|_\infty \lesssim [f]_{H^\eta}
\biggl(\eta(s)+s\int_s^\pi\frac{\eta(t)}{t^2}\,dt\biggr) \lesssim
\eta(s)[f]_{H^\eta},
\]
which proves~\eqref{eq:smoothing-error}.

Similarly, subtracting $f(x)$ under the integral when differentiating, we
obtain
\[
\|\nabla \mathcal P_sf\|_\infty \lesssim [f]_{H^\eta}
\biggl(\frac{\eta(s)}s+s\int_s^\pi\frac{\eta(t)}{t^3}\,dt\biggr) \lesssim
\frac{\eta(s)}s\,[f]_{H^\eta}.
\]
Since every smooth function $g$ on the sphere satisfies
$[g]_{H^1}=\|\nabla_{\mathbb
S^m}g\|_\infty$, this
proves~\eqref{eq:smoothing-gradient}.

Finally,
\[
|\mathcal P_sv(x)-\mathcal P_sv(y)|
\lesssim \|v\|_\infty\min\,\{1,\rho(x,y)/s\}.
\]
For $\rho(x,y)\le s$ we use the inequality $\eta(t)\ge(t/s)\eta(s)$, which
follows from concavity. For $\rho(x,y)\ge s$ we use the monotonicity of
$\eta$. This gives~\eqref{eq:smoothing-C}.
\end{proof}

\subsection{Logarithmic averaging of the Poisson semigroup}
Let $\eta$ and $\nu$ be moduli with the same index $\alpha\in(0,1)$. Fix
$L>2$. By the uniform convergence theorem for slowly varying
functions~\cite[Theorem~1.2.1]{BGT87} and a standard diagonal argument, we
can choose a piecewise constant parameter such that $q_h\to\infty$ as
$h\downarrow0$, $hq_h^{2L}\to0$, and
\begin{equation}\label{eq:window}
\zeta_h= \max_{\omega\in\{\eta,\nu\}}\,\sup_{q_h^{-2L}\le u\le q_h^{2L}}\,
\Bigl|\frac{\omega(hu)}{\omega(h)u^\alpha}-1\Bigr| \to0.
\end{equation}
Define the positive linear operator
\[
P_h=\frac1{\log q_h}\int_{hq_h}^{hq_h^2}\mathcal P_s\,\frac{ds}{s}.
\]
It preserves constants and the mean over the sphere,
\[
P_h\mathbf 1=\mathbf 1,\quad \int_{\mathbb S^m}P_hf\,d\sigma_m= \int_{\mathbb
S^m}f\,d\sigma_m,
\]
and satisfies $\|P_h\|\le1$.

\begin{lem}\label{lem:cutoff}
Set $\kappa_h=\eta(h)/\nu(h)$. For $f\in H^\eta$ and
$g_h=(I-P_h)\mathcal
P_{h/q_h}f$, we have, uniformly in $f$,
\begin{equation}\label{eq:cutoff-conclusion}
[g_h]_{H^\nu}
\le(1+o(1))\kappa_h,
\quad
\|(I-P_h)f-g_h\|_\infty=o(\eta(h)).
\end{equation}
\end{lem}

\begin{proof}
Let $u=\mathcal P_{h/q_h}f$. By~\eqref{eq:contraction}, we have
$[u]_{H^\eta}\le1$.

For $x,y\in\mathbb S^m$, set $\Delta_{x,y}v=v(x)-v(y)$ and $t=\rho(x,y)$.
Then
\[
\Delta_{x,y}(I-P_h)u=
\frac1{\log q_h}\int_{hq_h}^{hq_h^2}
\Delta_{x,y}(u-\mathcal P_su)\,\frac{ds}{s}.
\]
Split the integral into the regions $s<t$ and $s\ge t$. In the first region,
\eqref{eq:smoothing-error} gives
\[
|\Delta_{x,y}(u-\mathcal P_su)|\lesssim\eta(s),
\]
and in the second, $|\Delta_{x,y}u|\le\eta(t)$
and~\eqref{eq:smoothing-gradient} give
\[
|\Delta_{x,y}(u-\mathcal P_su)| \le \eta(t)+O\Bigl(t\,\frac{\eta(s)}s\Bigr).
\]
Hence
\[
|\Delta_{x,y}(I-P_h)u| \le \eta(t)+O\biggl(\frac{1}{\log q_h}
\biggl(\int_0^t\frac{\eta(s)}s\,ds+
t\int_t^\pi\frac{\eta(s)}{s^2}\,ds\biggr)\biggr).
\]
By~\eqref{eq:integral-RV}, this implies
\begin{equation}\label{eq:near-contraction}
[g_h]_{H^\eta}
\le 1+O\Bigl(\frac{1}{\log q_h}\Bigr).
\end{equation}

We also need three auxiliary estimates. Since
\[
g_h= \frac1{\log q_h}\int_{hq_h}^{hq_h^2} (u-\mathcal P_su)\,\frac{ds}{s},
\]
it follows from~\eqref{eq:smoothing-error} and the monotonicity of $\eta$
that
\[
\|g_h\|_\infty\lesssim \frac1{\log
q_h}\int_{hq_h}^{hq_h^2}\eta(s)\,\frac{ds}{s} \lesssim \eta(hq_h^2).
\]
Next, the same argument as in the proof of~\eqref{eq:contraction} shows that
the operators $\mathcal P_s$ do not increase the $H^1$-seminorm. Thus
\[
[g_h]_{H^1} \le [u]_{H^1}+[P_hu]_{H^1} \le2[u]_{H^1}
\lesssim\frac{q_h}{h}\,\eta\Bigl(\frac h{q_h}\Bigr)
\]
by~\eqref{eq:smoothing-gradient}. Finally,
\[
(I-P_h)f-g_h
=
(I-P_h)(I-\mathcal P_{h/q_h})f,
\]
and hence
\[
\|(I-P_h)f-g_h\|_\infty
\le2\|(I-\mathcal P_{h/q_h})f\|_\infty
\lesssim\eta\Bigl(\frac h{q_h}\Bigr).
\]
To summarize, we have
\begin{equation}\label{eq:aux-cutoff}
\|g_h\|_\infty\lesssim\eta(hq_h^2), \quad
[g_h]_{H^1}\lesssim\frac{q_h}{h}\,\eta\Bigl(\frac h{q_h}\Bigr), \quad
\|(I-P_h)f-g_h\|_\infty\lesssim\eta\Bigl(\frac h{q_h}\Bigr).
\end{equation}

It remains to compare the moduli. If $hq_h^{-2L}\le t\le hq_h^{2L}$,
then~\eqref{eq:window} and~\eqref{eq:near-contraction} give
\[
\frac{|\Delta_{x,y}g_h|}{\kappa_h\nu(t)}\le \Bigl(1+O\Bigl(\frac{1}{\log
q_h}\Bigr)\Bigr) \frac{1+\zeta_h}{1-\zeta_h}= 1+o(1).
\]

Now suppose that $t<hq_h^{-2L}$. By Potter's bound,
\[
\frac{\nu(t)}{\nu(h)}\gtrsim \Bigl(\frac th\Bigr)^{\alpha+(1-\alpha)/2}.
\]
Moreover, by~\eqref{eq:window},
\[
\frac{\eta(h/q_h)}{\eta(h)}
=(1+o(1))q_h^{-\alpha}.
\]
Using the second estimate in~\eqref{eq:aux-cutoff}, we obtain, uniformly for
$x,y\in\mathbb
S^m$, $x\ne y$,
\[
\frac{|\Delta_{x,y}g_h|}{\kappa_h\nu(t)}\lesssim q_h^{1-\alpha} \Bigl(\frac
th\Bigr)^{(1-\alpha)/2} \lesssim q_h^{-(L-1)(1-\alpha)} =o(1).
\]

Finally, consider $t>hq_h^{2L}$. Fix a sufficiently small $t_0>0$. For
$hq_h^{2L}<t\le t_0$, Potter's bound gives
\[
\frac{\nu(t)}{\nu(h)}\gtrsim \Bigl(\frac th\Bigr)^{\alpha/2}.
\]
It follows from~\eqref{eq:window} and the first estimate
in~\eqref{eq:aux-cutoff} that
\[
\frac{|\Delta_{x,y}g_h|}{\kappa_h\nu(t)}\lesssim q_h^{2\alpha} \Bigl(\frac
th\Bigr)^{-\alpha/2} \lesssim q_h^{-(L-2)\alpha} =o(1).
\]
If $t_0\le t\le\pi$, then by monotonicity $\nu(t)\ge\nu(t_0)$, so
\[
\frac{|\Delta_{x,y}g_h|}{\kappa_h\nu(t)}\lesssim q_h^{2\alpha}\nu(h).
\]
Since $\nu$ is regularly varying with index $\alpha$, we have
$\nu(h)/h^{\alpha/2}\to0$. Also, $hq_h^{2L}\to0$ and $L>2$ imply
$hq_h^4\to0$. Hence
\[
q_h^{2\alpha}\nu(h)= \frac{\nu(h)}{h^{\alpha/2}} \,(hq_h^4)^{\alpha/2} \to0.
\]
This proves the first estimate in~\eqref{eq:cutoff-conclusion}.

Finally, the third estimate in~\eqref{eq:aux-cutoff} and~\eqref{eq:window}
give
\[
\frac{\|(I-P_h)f-g_h\|_\infty}{\eta(h)}
\lesssim
\frac{\eta(h/q_h)}{\eta(h)}
=
(1+o(1))q_h^{-\alpha}
\to0,
\]
which proves the second estimate in~\eqref{eq:cutoff-conclusion}.
\end{proof}

\subsection{Transferring approximation estimates between $H^\eta$ and
$H^\nu$}

Let
\[
\mathcal C_0= \biggl\{f\in C(\mathbb S^m)\colon \int_{\mathbb
S^m}f\,d\sigma_m=0\biggr\},\quad \mathcal M_0= \bigl\{\mu\in\mathcal
M_b(\mathbb S^m)\colon \mu(\mathbb S^m)=0\bigr\}
\]
and let $P_h^*\colon\mathcal M_b(\mathbb S^m)\to\mathcal M_b(\mathbb S^m)$ be
the adjoint operator defined by
\[
\int_{\mathbb S^m} f\,d(P_h^*\mu)
=
\int_{\mathbb S^m} P_hf\,d\mu.
\]

\begin{lem}\label{lem:P-invertible}
For each fixed $h$, the operators
\[
I-P_h\colon\mathcal C_0\to\mathcal C_0,\quad (I-P_h)^*\colon\mathcal
M_0\to\mathcal M_0
\]
are invertible.
\end{lem}

\begin{proof}
The operator $P_h$ has kernel
\[
p_h(x,y)=
\frac1{\log q_h}\int_{hq_h}^{hq_h^2}
K_s(x,y)\,\frac{ds}{s}.
\]
Since $p_h$ is continuous and strictly positive on
$\mathbb S^m\times\mathbb S^m$, we can choose $0<\gamma_h<1$ such that
$p_h(x,y)\ge\gamma_h$ for all $x,y\in\mathbb S^m$. Thus
\[
P_h=\gamma_h\proj_0+(1-\gamma_h)Q_h,
\]
where $Q_h$ is a positive operator that preserves constants and the mean over
the sphere. Hence the subspaces $\mathcal C_0$ and $\mathcal M_0$ are
invariant under $P_h$ and $P_h^*$, respectively, and
\[
\|P_h\|_{\mathcal C_0}\le1-\gamma_h,\quad
\|P_h^*\|_{\mathcal M_0}\le1-\gamma_h.
\]
Thus $I-P_h$ and $(I-P_h)^*$ are invertible on the respective subspaces.
\end{proof}

In the rest of the proof of Theorem~\ref{thm:rv}, we consider
finite-dimensional subspaces $F\subset C(\mathbb S^m)$ for which
\[
E(H^\nu,F)<\infty.
\]
Since the class $H^\nu$ contains all constant functions, every such $F$
satisfies $\mathbf1\in F$. We establish a general transfer principle for
these approximating subspaces.

\begin{lem}\label{lem:F-deform}
Let
\begin{equation}\label{eq:F-deform}
F_h= \bigl\{g\in C(\mathbb S^m)\colon (I-P_h)g\in F\bigr\}.
\end{equation}
Then
\begin{equation}\label{eq:F-dimension}
\dim F_h=\dim F,\quad F_h^\perp=(I-P_h)^*(F^\perp).
\end{equation}
\end{lem}

\begin{proof}
Since $\mathbf1\in F$,
\[
C(\mathbb S^m)=\mathbb R\mathbf1\oplus\mathcal C_0,\quad
F=\mathbb R\mathbf1\oplus(F\cap\mathcal C_0).
\]
By Lemma~\ref{lem:P-invertible},
\[
F_h=
\mathbb R\mathbf1\oplus
\bigl((I-P_h)|_{\mathcal C_0}\bigr)^{-1}(F\cap\mathcal C_0),
\]
so $\dim F_h=\dim F$.

For the second equality, one inclusion follows directly
from~\eqref{eq:F-deform}. Conversely, if $\mu\in F_h^\perp$, then
$\mu\in\mathcal M_0$. Set
\[
\lambda=
\bigl((I-P_h)^*|_{\mathcal M_0}\bigr)^{-1}\mu.
\]
For $f\in F$, write $f=c\mathbf1+f_0$ with $f_0\in F\cap\mathcal C_0$. By
Lemma~\ref{lem:P-invertible}, there is a function $g_0\in\mathcal C_0$ such
that $(I-P_h)g_0=f_0$. Then $g_0\in F_h$ and
\[
\int_{\mathbb S^m}f\,d\lambda= \int_{\mathbb S^m}f_0\,d\lambda= \int_{\mathbb
S^m}g_0\,d\mu=0.
\]
Hence $\lambda\in F^\perp$, which proves~\eqref{eq:F-dimension}.
\end{proof}

\begin{prop}\label{prop:transfer}
Suppose that
\begin{equation}\label{eq:good-F}
E(H^\nu,F)\lesssim\nu(h),
\end{equation}
where the constant is independent of $h$. Then as $h\to 0$,
\begin{equation}\label{eq:deformed-transfer}
E(H^\eta,F_h)\le (1+o(1))\, \frac{\eta(h)}{\nu(h)}\, E(H^\nu,F) +o(\eta(h)).
\end{equation}
The remainder terms are uniform over all $F$ for which the constant
in~\eqref{eq:good-F} is bounded independently of $F$ and $h$.
\end{prop}

\begin{proof}
By~\eqref{eq:smoothing-C} and the monotonicity of $\nu$, we have
\[
[P_hv]_{H^\nu} \lesssim \frac{1}{\nu(hq_h)}\,\|v\|_\infty.
\]
For $\mu\in F^\perp$ and any continuous function $v$,
\[
\biggl|\int_{\mathbb S^m}v\,d\mu\biggr|\le [v]_{H^\nu}E(H^\nu,F)\|\mu\|.
\]
Thus
\[
\|P_h^*\mu\|\lesssim \frac{E(H^\nu,F)}{\nu(hq_h)}\,\|\mu\|\lesssim
\frac{\nu(h)}{\nu(hq_h)}\,\|\mu\| =o(1)\|\mu\|.
\]
It follows that
\begin{equation}\label{eq:P-dual-near}
\|(I-P_h)^*\mu\|
\ge(1-o(1))\|\mu\|,
\quad \mu\in F^\perp.
\end{equation}

Let $\lambda\in F_h^\perp$, $\|\lambda\|\le1$. By~\eqref{eq:F-dimension},
there is a measure $\mu\in F^\perp$ such that $\lambda=(I-P_h)^*\mu$,
and~\eqref{eq:P-dual-near} gives $\|\mu\|\le1+o(1)$. For $f\in H^\eta$, take
$g_h$ as in Lemma~\ref{lem:cutoff}. Then
\begin{align*}
\biggl|\int f\,d\lambda\biggr|&= \biggl|\int (I-P_h)f\,d\mu\biggr|\\ &\le
\biggl|\int g_h\,d\mu\biggr| +\|(I-P_h)f-g_h\|_\infty\|\mu\|\\ &\le (1+o(1))\,
\frac{\eta(h)}{\nu(h)}\,E(H^\nu,F) +o(\eta(h)).
\end{align*}
By the Hahn--Banach theorem and the Riesz representation theorem, this
gives~\eqref{eq:deformed-transfer}.
\end{proof}

\subsection{Completion of the proof}
On $\mathcal H_k$, the operator $P_h$ acts by multiplication by
\[
p_{h,k}= \frac1{\log q_h} \int_{hq_h}^{hq_h^2}e^{-ks}\,\frac{ds}{s}, \quad
p_{h,0}=1,\quad 0<p_{h,k}<1,\quad k\ge1.
\]
Hence
\begin{equation}\label{eq:Pi-invariance}
\bigl\{g\in C(\mathbb S^m):(I-P_h)g\in\Pi_n\bigr\}= \Pi_n.
\end{equation}

Applying Proposition~\ref{prop:transfer} with
\[
h=\frac1n,\quad F=\Pi_n,
\]
and using~\eqref{eq:orders} and~\eqref{eq:Pi-invariance}, we obtain
\[
e_n(\eta)\le (1+o(1))\,\frac{\eta(1/n)}{\nu(1/n)}\,e_n(\nu) +o(\eta(1/n)).
\]
By~\eqref{eq:orders}, the last term can be absorbed into the main term, so
\[
e_n(\eta)\le (1+o(1))\,\frac{\eta(1/n)}{\nu(1/n)}\,e_n(\nu).
\]
Interchanging $\eta$ and $\nu$, we obtain~\eqref{eq:main-e}.

For the widths, set $h=N^{-1/m}$ and choose $F_N$, $\dim F_N\le N$, so that
\[
E(H^\nu,F_N)
\le
D_N(\nu)+N^{-1}\nu(h).
\]
Then~\eqref{eq:orders} implies~\eqref{eq:good-F}. By
Lemma~\ref{lem:F-deform},
\[
\dim (F_N)_h=\dim F_N\le N.
\]
Thus Proposition~\ref{prop:transfer} gives
\[
\begin{aligned}
D_N(\eta) &\le E(H^\eta,(F_N)_h)\\ &\le (1+o(1))\,\frac{\eta(h)}{\nu(h)}\,
\Bigl(D_N(\nu)+N^{-1}\nu(h)\Bigr) +o(\eta(h))\\ &= (1+o(1))\,
\frac{\eta(h)}{\nu(h)}\,D_N(\nu) +o(\eta(h)).
\end{aligned}
\]
Here the additional term satisfies
\[
\frac{\eta(h)}{\nu(h)}\,N^{-1}\nu(h)= N^{-1}\eta(h)= o(\eta(h)).
\]
Finally, by~\eqref{eq:orders} we have $D_N(\nu)\asymp\nu(h)$, so
\[
D_N(\eta)\le (1+o(1))\, \frac{\eta(h)}{\nu(h)}\, D_N(\nu).
\]
Interchanging $\eta$ and $\nu$ gives the reverse inequality and
hence~\eqref{eq:main-D}. This proves Theorem~\ref{thm:rv}.

\section{Proofs of the corollaries}

\begin{proof}[Proof of Corollary~\ref{cor:sharp-Jackson}]
Set $e_n=E_n(H^1)$. For fixed $p\in\mathbb S^m$, we have
$\rho(\Cdot,p)\in H^1\setminus\Pi_n$. Since $\dim \Pi_n<\infty$, it follows
that $e_n>0$. By Lemma~\ref{lem:constants-F}, we have $2e_n\le\pi$. For a
constant function $f$, the assertion is clear. If $f\in C(\mathbb S^m)$ is
nonconstant, then $\widetilde\omega_f$ is a modulus and
$[f]_{H^{\widetilde\omega_f}}\le1$. Applying Proposition~\ref{prop:basic}
with $F=\Pi_n$, we obtain
\[
E_n(f)\le \frac12\,\widetilde\omega_f(2e_n).
\]
Hence $\widetilde t_n^*\le2e_n$. Conversely, if
\[
E_n(f)\le\frac12\,\widetilde\omega_f(t),\quad \forall\,f\in C(\mathbb S^m),
\]
then for $f\in H^1$ we have $\widetilde\omega_f(t)\le t$. Taking the supremum
over $H^1$ gives $e_n\le t/2$.

Thus $\widetilde t_n^*=2E_n(H^1)$. The asymptotic relation
$\widetilde t_n^*\sim
2\mathcal A_{1,m}/n$ follows from
Theorem~\ref{thm:bernstein-sphere} with $\alpha=1$.
\end{proof}

\begin{proof}[Proof of Corollary~\ref{cor:exact-E}]
First let $0<\alpha<1$ and $\omega(t)=t^\alpha L(t)$. In
Theorem~\ref{thm:rv}, take $\eta=\omega$ and $\nu(t)=t^\alpha$. Then
\[
E_n(H^\omega)
\sim L(1/n)E_n(H^\alpha)
\sim\mathcal A_{\alpha,m}\omega(1/n).
\]
By regular variation,
\[
\frac12\,
\omega\Bigl(\frac{(2\mathcal A_{\alpha,m})^{1/\alpha}}{n}\Bigr)
\sim
\mathcal A_{\alpha,m}\omega(1/n),
\]
which gives the required formula.

Now consider the case $\alpha=1$. Proposition~\ref{prop:basic} and the limit
theorem give the upper bound
\[
E_n(H^\omega)\le\frac12\,\omega\bigl(2E_n(H^1)\bigr)
=(1+o(1))\mathcal A_{1,m}\omega(1/n).
\]
In the last step we used $nE_n(H^1)\to\mathcal A_{1,m}$ and the regular
variation of $\omega$ with index~$1$.

For the lower bound, fix a bounded function $f\in H^1(\mathbb R^m)$ with
oscillation $B=\osc_{\mathbb R^m}f$. The case $B=0$ is trivial. Set
\[
c_n= \inf_{s>0}\, \frac{\omega(s/n)} {\omega(1/n)\min\,\{s,B\}}.
\]
By concavity, $\omega(t)/t$ is nonincreasing. Since $\omega(t)$
is nondecreasing, the infimum is attained at $s=B$. As $\omega$ is
regularly varying with index~$1$, we obtain
\begin{equation}\label{eq:cn-endpoint}
c_n=\frac{\omega(B/n)}{B\omega(1/n)}\to1.
\end{equation}

As in the proof of the lower bound in Theorem~\ref{thm:bernstein-sphere}, set
\[
f_n(x)=c_n\omega(1/n)f(n\pr_px),\quad x\in\mathbb S^m.
\]
Then $f_n\in H^\omega$, since for $s=n|\!\pr_px-\pr_py|$ we have
\[
|f_n(x)-f_n(y)|\le c_n\omega(1/n)\min\,\{s,B\}\le
\omega(s/n)\le\omega(\rho(x,y)).
\]
The rest of the argument applies without change and gives
\[
\dist(f,\mathcal B_1^m)\le \liminf_{n\to\infty} \frac{E_n(H^\omega)}
{c_n\omega(1/n)}.
\]
Taking the supremum over all bounded $f\in H^1(\mathbb R^m)$ and using
Lemma~\ref{lem:A-bounded} and~\eqref{eq:cn-endpoint}, we obtain the required
lower bound with constant $\mathcal A_{1,m}$.
\end{proof}

\begin{proof}[Proof of Corollary~\ref{cor:width-main}]
Formula~\eqref{eq:width-transfer-main} follows directly from
Theorem~\ref{thm:rv}. Now let $\omega(t)=tL(t)$. By
Proposition~\ref{prop:basic},
\[
d_N(H^\omega)\le \frac12\,\omega\bigl(2d_N(H^1)\bigr).
\]
The geometric bounds of Babenko and Pichugov give $d_N(H^1)\asymp N^{-1/m}$.
The uniform convergence theorem for slowly varying functions therefore gives
\[
L\bigl(2d_N(H^1)\bigr)\sim L(N^{-1/m}),
\]
which proves~\eqref{eq:width-endpoint-upper}.

Finally, let $N_n\le N<N_{n+1}$. By the monotonicity of widths,
\[
D_N(\omega)\le D_{N_n}(\omega)\le e_n(\omega).
\]
Since $N_n\sim (2/m!)n^m$, we have
\[
\frac1n
\sim
\Bigl(\frac{2}{m!}\Bigr)^{1/m}N^{-1/m}.
\]
By Corollary~\ref{cor:exact-E} and regular variation,
\[
\limsup_{N\to\infty}
\frac{D_N(\omega)}
{\omega(N^{-1/m})}
\le
\Bigl(\frac{2}{m!}\Bigr)^{\alpha/m}
\mathcal A_{\alpha,m},
\]
which proves~\eqref{eq:width-A-upper}.
\end{proof}

\begin{rem}
The comparison theorem shows that the slowly varying factor does not affect
the relative asymptotic efficiency of the space of spherical polynomials. If
$0<\alpha<1$ and $\omega(t)=t^\alpha L(t)$, then
\[
\frac{E_n(H^\omega)}{d_{N_n}(H^\omega)}\sim
\frac{E_n(H^\alpha)}{d_{N_n}(H^\alpha)}.
\]
Indeed,
\[
N_n^{-1/m}\sim \Bigl(\frac{m!}{2}\Bigr)^{1/m}\frac1n,
\]
and since $L$ is slowly varying, we can replace $L(N_n^{-1/m})$ by $L(1/n)$.

In particular, for a modulus of the form~\eqref{omega-beta} with $0<\alpha<1$
we have
\[
E_n(H^\omega)\sim \mathcal A_{\alpha,m} n^{-\alpha}\bigl(\log(An)\bigr)^\beta,
\quad d_N(H^\omega) \sim \bigl(\log(AN^{1/m})\bigr)^\beta d_N(H^\alpha).
\]
\end{rem}

\section{Bounds for the constant $\mathcal A_{1,m}$}

We now consider the case $\alpha=1$ in more detail. Here $H^1(\mathbb R^m)$
is the Lipschitz class, which allows us to relate the constant
$\mathcal A_{1,m}$ to the geometry of lattices and to duality in optimal
transport. Recall that $\mathcal
A_{1,1}=\pi/2$. Let $q_{\nu,1}$ denote the
first positive zero of the Bessel function $J_\nu$.

\begin{prop}
For every $m\ge1$, we have
\begin{equation}\label{eq:A1m-explicit-upper}
\mathcal A_{1,m}\le \sqrt2\,q_{m/2-1,1}.
\end{equation}
Moreover, as $m\to\infty$,
\begin{equation}\label{eq:A1m-asymptotic-window}
\frac{m}{2e}+\frac{2}{e}\,\log m-O(1)\le\mathcal A_{1,m}
\le\frac{m}{\sqrt2}+O(m^{1/3}).
\end{equation}
\end{prop}

\begin{proof}
\textit{Lower bound.} Let $\Lambda=M\mathbb Z^m$ be a lattice, where $M$ is a
nonsingular $m\times m$ matrix. Let $\Lambda^*=(M^{-1})^{T}\mathbb
Z^m$ be
the dual lattice, $\mu(\Lambda)$ the covering radius of the original lattice,
and $\lambda_1(\Lambda^*)$ the length of a shortest nonzero vector
in~$\Lambda^*$. The function
\[
f_a(x)=\dist(x,a\Lambda),\quad 0<a<2\pi\lambda_1(\Lambda^*),
\]
is $1$-Lipschitz and $a\Lambda$-periodic.

Take any $G\in\mathcal B_1^m$ such that $\|f_a-G\|_\infty<\infty$.
Since~$f_a$ is bounded, $G$ is also bounded on $\mathbb R^m$. For $N\ge1$,
set
\[
G_N(x)
=
\frac{1}{(2N+1)^m}
\sum_{\substack{k\in\mathbb Z^m\\ \|k\|_\infty\le N}}
G(x+aMk).
\]
Since translations preserve the spectrum, $G_N\in\mathcal B_1^m$. Moreover,
by the $a\Lambda$-periodicity of~$f_a$,
\[
f_a(x)-G_N(x)= \frac{1}{(2N+1)^m} \sum_{\substack{k\in\mathbb Z^m\\
\|k\|_\infty\le N}} \bigl(f_a(x+aMk)-G(x+aMk)\bigr),
\]
so $\|f_a-G_N\|_\infty\le \|f_a-G\|_\infty$. In particular, the family
$\{G_N\}$ is uniformly bounded on $\mathbb R^m$. By the standard compactness
theorem for entire functions of fixed exponential type, there is a sequence
$N_j\to\infty$ such that $G_{N_j}\to
\widetilde G\in\mathcal B_1^m$ locally
uniformly. For each standard basis vector we have
\[
\|G_N(\,\cdot+aMe_s)-G_N\|_\infty\le \frac{2\|G\|_\infty}{2N+1}\to 0,\quad
s=1,\dots,m.
\]
Thus $\widetilde G$ is $a\Lambda$-periodic and
$\|f_a-\widetilde G\|_\infty\le \|f_a-G\|_\infty$.

By $a\Lambda$-periodicity, all nonzero frequencies of $\widetilde G$ belong
to $2\pi a^{-1}\Lambda^*$ and hence have length at least
$2\pi
a^{-1}\lambda_1(\Lambda^*)>1$. Thus $\widetilde G$ is constant. Since
$G$ was arbitrary,
\[
\dist(f_a,\mathcal B_1^m)
\ge
\inf_{c\in\mathbb R}\|f_a-c\|_\infty.
\]
The reverse inequality is immediate since the constants belong to
$\mathcal
B_1^m$. Thus
\[
\dist(f_a,\mathcal B_1^m)= \inf_{c\in\mathbb R}\,\|f_a-c\|_\infty=
\frac12\,\osc_{\mathbb R^m}f_a= \frac a2\,\mu(\Lambda).
\]
Letting $a\uparrow2\pi\lambda_1(\Lambda^*)$, we obtain
\begin{equation}\label{eq:A1m-lattice-lower}
\mathcal A_{1,m} \ge \pi\sup_\Lambda \mu(\Lambda)\lambda_1(\Lambda^*).
\end{equation}

In particular, taking $\Lambda=\mathbb Z^m$ gives
$\mathcal A_{1,m}\ge\pi\sqrt m/2$. This bound is sharp for $m=1$ but is weak
for large $m$. To improve it, we use the well-known identity
\[
\mu(\Lambda)\lambda_1(\Lambda^*)= 2v_m^{-2/m}
\bigl(\theta(\Lambda)\delta(\Lambda^*)\bigr)^{1/m},
\]
where $v_m$ is the volume of the ball $B_{1}^{m}$, $\theta(\Lambda)$ is the
covering density of~$\Lambda$, and $\delta(\Lambda^{*})$ is the packing
density of~$\Lambda^*$. By Klartag's bound~\cite{Kla25}, there are lattices
with $\delta(\Lambda^*)\ge
c\,m^2\,2^{-m}$ for some absolute constant $c>0$
(see~\cite{Re26} for a refinement of this constant). On the other hand, the
classical lower bound of Coxeter, Few, and Rogers~\cite{CFR59} gives
$\theta(\Lambda)\ge c_1m$ with an absolute constant $c_1>0$. By Stirling's
formula,
\[
v_m^{-2/m}= \frac{m}{2\pi e}\,\exp\Bigl(\frac{\log m+O(1)}{m}\Bigr).
\]
Substituting these estimates into~\eqref{eq:A1m-lattice-lower}, we obtain
\[
\mathcal A_{1,m}\ge \frac{m}{2e}\,\exp\Bigl(\frac{4\log m+O(1)}{m}\Bigr)=
\frac{m}{2e} +\frac{2}{e}\,\log m +O(1).
\]
Hence, for some absolute constant $C>0$,
\[
\mathcal A_{1,m}\ge \frac{m}{2e} +\frac{2}{e}\,\log m -C.
\]

\textit{Upper bound.} Let $b>0$ and let
$\mathbb T_b^m=\mathbb R^m/(b\mathbb
Z^m)$ be the torus with the geodesic
metric $\rho$. Let $V_b$ be the space of trigonometric polynomials with
frequencies in $2\pi b^{-1}\mathbb Z^m\cap
\overline{B_1^m}$. For functions
$g\in C(\mathbb T_b^m)$, set
\[
A_b= \sup_{[g]_{H^1(\mathbb T_b^m)}\le1}\dist(g,V_b).
\]

We claim that
\begin{equation}\label{eq:A1m-torus-limit}
\mathcal A_{1,m}\le A_*=\sup_{b>0}A_b.
\end{equation}
Indeed, the inequality is trivial if $A_*=\infty$, so assume that
$A_*<\infty$. By Lemma~\ref{lem:A-bounded}, it suffices to consider bounded
functions $f\in H^1(\mathbb R^m)$. Let $\|f\|_\infty\le M$, $R_j\to\infty$,
and $b_j>4R_j$. Then the ball $B_{R_j}^m$ embeds isometrically into
$\mathbb T_{b_j}^m$. Hence, by McShane's theorem, the restriction
$f|_{B_{R_j}^m}$ has a $1$-Lipschitz extension to $\mathbb T_{b_j}^m$.
Clipping this extension to the interval $[-M,M]$, we obtain a function $f_j$
that agrees with $f$ on $B_{R_j}^m$ and satisfies
\[
[f_j]_{H^1(\mathbb T_{b_j}^m)}\le1, \quad \|f_j\|_\infty\le M.
\]
Choose $T_j\in V_{b_j}$ so that $\|f_j-T_j\|_\infty\le A_*+j^{-1}$. The
polynomials $T_j$, viewed as functions on $\mathbb R^m$, belong to
$\mathcal B_1^m$ and are uniformly bounded. By compactness for entire
functions of bounded exponential type, a subsequence converges locally
uniformly to $G\in\mathcal B_1^m$. Then
\[
|f(x)-G(x)|\le A_*,\quad x\in\mathbb R^m,
\]
which proves~\eqref{eq:A1m-torus-limit}.

For a measure $\nu$ on $\mathbb T_b^m$, let $\widehat\nu(k)$,
$k\in\mathbb Z^m$, denote its Fourier coefficients. Taking $F=V_b$
in~\eqref{eq:H1-transport-duality}, we obtain
\begin{equation}\label{A-b}
A_b=\frac12\,\sup\,\Bigl\{ W_1(\nu^+,\nu^-)\colon \nu^\pm\in \mathcal P(\mathbb
T_b^m),\ \widehat{\nu^+}(k)=\widehat{\nu^-}(k),\ k\in\mathbb Z^m,\ |2\pi k|\le
b \Bigr\}.
\end{equation}

Fix $0<r<1$ and choose a real-valued even function
$h\in\mathcal
S(\mathbb R^m)$ such that $\|h\|_2=1$ and
$\supp\widehat h\subset B_{r/2}^m$. Set
\begin{equation}\label{S-def}
S=\int_{\mathbb R^m}|u|^2h^2(u)\,du.
\end{equation}
On the torus $\mathbb T_b^m$, consider the periodic functions
\[
H_0(z)=\sum_{l\in\mathbb Z^m}h^2(z+bl),\quad
H_1(z)=\sum_{l\in\mathbb Z^m}(z+bl)h^2(z+bl).
\]
Since
\[
\supp\widehat{h^2}\subset B_r^m,\quad
\supp\widehat{x_jh^2}\subset B_r^m,\quad j=1,\dots,m,
\]
the condition on the Fourier coefficients of an admissible pair $\nu^\pm$
implies that the smoothed measures agree, as do their first moments. Thus
\[
q_0=\nu^+*H_0=\nu^-*H_0,\quad q_1=\nu^+*H_1=\nu^-*H_1,
\]
where the convolutions are taken on the torus and integration over the torus
is with respect to unnormalized Lebesgue measure $dz$. We have $q_0\ge0$ and
$\int_{\mathbb
T_b^m}q_0=1$.

Set
\[
Q_b=[0,b)^m,\quad X_b=Q_b^3\times(\mathbb Z^m)^2.
\]
For $z,x,y\in Q_b$ and $l,k\in\mathbb Z^m$, write
\[
u=z-x+bl,\quad v=z-y+bk.
\]
Let $\mu_{\mathbb Z^m}=\sum_{j\in\mathbb Z^m}\delta_j$ be counting measure on
$\mathbb Z^m$. On $X_b$ define the measure
\[
d\Gamma(z,x,y,l,k)=
\frac{h^2(u)h^2(v)}{q_0(z)}
\,dz\,d\nu^+(x)\,d\nu^-(y)\,
d\mu_{\mathbb Z^m}(l)\,d\mu_{\mathbb Z^m}(k),
\]
where the quotient is taken to be zero when $q_0(z)=0$.

It follows directly from the definition of $q_0$ that $\Gamma$ is a
probability measure and that its $(x,y)$-marginal is a transport plan between
$\nu^+$ and $\nu^-$. Moreover,
\[
\rho(x,y)\le |u-v|.
\]
The equality of the first moments and the definition of $S$ give
\[
\int_{X_b}|u|^2\,d\Gamma =\int_{X_b}|v|^2\,d\Gamma=S,\quad \int_{X_b}\langle
u,v\rangle\,d\Gamma =\int_{Q_b}\frac{|q_1(z)|^2}{q_0(z)}\,dz,
\]
where the quotient is taken to be zero when $q_0=0$. This convention is
justified since $q_1=0$ whenever $q_0=0$, and the Cauchy--Schwarz inequality
gives $\int_{Q_b}|q_1|^2/q_0\le S$.

Hence, by the Cauchy--Schwarz inequality,
\[
W_1(\nu^+,\nu^-)^2
\le\int_{X_b}|u-v|^2\,d\Gamma
=2S-2\int_{Q_b}\frac{|q_1(z)|^2}{q_0(z)}\,dz
\le2S.
\]
This bound is independent of $b$ and of the choice of the admissible pair
$\nu^\pm$. Thus~\eqref{eq:A1m-torus-limit}, \eqref{A-b}, \eqref{S-def}, and
Plancherel's identity give
\[
\mathcal A_{1,m}^{2}\le \frac S2= \frac12\,
\frac{\int_{B_{r/2}^m}|\nabla\widehat h(\xi)|^2\,d\xi}
{\int_{B_{r/2}^m}|\widehat h(\xi)|^2\,d\xi}.
\]
By the variational principle (the evenness condition is immaterial here), the infimum of $S$ over all admissible
functions $h$ is the first Dirichlet eigenvalue of the ball (see,
e.g.,~\cite{FLPS23}),
\[
\lambda_1(-\Delta,B_{r/2}^m) =\frac{4q_{m/2-1,1}^{\,2}}{r^2},\quad
\text{hence}\quad \mathcal A_{1,m}\le\frac{\sqrt2\,q_{m/2-1,1}}{r}.
\]

Letting $r$ tend to $1$ gives~\eqref{eq:A1m-explicit-upper}. From the
asymptotic formula~\cite[10.21.40]{DLMF}
\[
q_{\nu,1}=\nu+O(\nu^{1/3}),\quad \nu\to\infty,
\]
we obtain the upper bound in~\eqref{eq:A1m-asymptotic-window}.
\end{proof}

\begin{rem}
It follows from~\eqref{eq:A1m-asymptotic-window} that
\[
(0.183\ldots)m+(0.735\ldots)\log m-O(1)\le \mathcal A_{1,m}\le
(0.707\ldots)m+O(m^{1/3}).
\]
In particular, $\mathcal A_{1,m}$ grows linearly with the dimension. This
growth is due to nonradial functions, since for every $m\ge1$ we have
\[
\sup_{\substack{f\in H^1(\mathbb R^m)\\ f(x)=f_0(|x|)}}
\dist(f,\mathcal B_1^m)=\frac{\pi}{2}.
\]
Indeed, the even extension of $f_0$ is a $1$-Lipschitz function
on~$\mathbb R$. The restriction of any function in $\mathcal B_1^m$ to a line
belongs to $\mathcal B_1^1$, so
\begin{equation}\label{eq:E-radial-reduction}
\dist(f,\mathcal B_1^m)\ge \dist(f_0,\mathcal B_1^1).
\end{equation}
Since $f_0$ is even, it suffices to consider even functions when computing
$\dist(f_0,\mathcal B_1^1)$. For any such $g_0\in\mathcal B_1^1$, the radial
extension $g(x)=g_0(|x|)$ belongs to~$\mathcal B_1^m$. This gives the reverse
inequality in~\eqref{eq:E-radial-reduction}. Thus equality holds, and the
radial problem is equivalent to the one-dimensional problem for even
functions. In one dimension, $\mathcal A_{1,1}=\pi/2$, and the triangular
waves $f_{0,a}(t)=\dist(t,a\mathbb Z)$ form an asymptotically extremal
family, since
\[
\dist(f_{0,a},\mathcal B_1^1)=\frac a4\to\frac{\pi}{2}, \quad a\uparrow2\pi.
\]
\end{rem}

\section{Open problems}

\subsection{The optimal argument in Jackson's inequality}
For the sphere $\mathbb{S}^{m}$, $m\ge2$, Remark~\ref{rem-tn} gives
\[
E_n(H^1)\le t_n^*\le 2E_n(H^1).
\]
Hence
\[
\mathcal A_{1,m}\le \liminf_{n\to\infty}nt_n^*\le \limsup_{n\to\infty}nt_n^*\le
2\mathcal A_{1,m}.
\]
It remains to determine the exact asymptotic constant for $t_n^*$.

\subsection{The exact constant for widths}
For $m\ge2$ and $0<\alpha\le1$, the problem is to prove that the following
limit exists and to determine its value
\[
\mathcal D_{\alpha,m}= \lim_{N\to\infty} N^{\alpha/m}d_N(H^\alpha(\mathbb
S^m)).
\]
If the limit exists, it is natural to ask whether $\mathcal D_{\alpha,m}$
equals
\[
\Bigl(\frac{2}{m!}\Bigr)^{\alpha/m} \mathcal A_{\alpha,m}.
\]
Such an equality would mean that the spaces $\Pi_n$ are asymptotically
optimal for $N=\dim\Pi_n$. For $0<\alpha<1$, a solution would also give the
exact constant for all moduli $t^\alpha L(t)$ by Theorem~\ref{thm:rv}.

\subsection{The endpoint case $\alpha=1$ for widths}
For $m\ge2$ and $\alpha=1$, the reverse inequality in~\eqref{eq:width-endpoint-upper}
remains open. The argument used to prove the comparison theorem runs into a
logarithmic obstruction here, since for $\eta(t)=t$ the estimate
\[
t\int_t^\pi\frac{\eta(u)}{u^2}\,du \lesssim \eta(t)
\]
no longer holds.

\subsection{Asymptotics of $\mathcal A_{1,m}$ as $m\to\infty$}
We have the bounds~\eqref{eq:A1m-asymptotic-window}. It remains to prove the
existence of the limit
\[
\lim_{m\to\infty}
\frac{\mathcal A_{1,m}}m
\]
and to determine its exact value.

\subsection{Two-point homogeneous spaces}
It would be interesting to extend the results of this paper to arbitrary
compact two-point homogeneous spaces. Up to scaling, these are the sphere
$\mathbb S^m$ considered here, the real, complex, and quaternionic projective
spaces, and the Cayley projective plane. Order estimates for approximation
and widths are known for these spaces as well.

\subsection*{Use of artificial intelligence}
Generative AI tools were used in the preparation of this paper. The author
formulated the problems, obtained the preliminary results, carried out the
final checks, and takes responsibility for the content of the paper.

\end{document}